\documentclass[11pt]{amsart}

\usepackage[T1]{fontenc}
\usepackage{lmodern}
\usepackage[a4paper,margin=1.05in]{geometry}
\usepackage{amssymb,mathtools}
\usepackage[expansion=false]{microtype}
\usepackage{hyperref}
\hypersetup{
  colorlinks=true,
  linkcolor=blue,
  citecolor=blue,
  urlcolor=blue,
  pdftitle={A Transfer Principle for Divergent Subsequence Cesaro Means in Orlicz Spaces},
  pdfauthor={Ushangi Goginava}
}

\newtheorem{theorem}{Theorem}[section]
\newtheorem*{proposition}{Proposition}

\newcommand{\T}{\mathbb{T}}
\newcommand{\N}{\mathbb{N}}
\newcommand{\Z}{\mathbb{Z}}
\newcommand{\dd}{\,d}
\newcommand{\dref}[2]{\href{https://doi.org/#1}{#2}}

\begin{document}

\title[A Transfer Principle for Divergent Subsequence Ces\`aro Means]
  {A Transfer Principle for Divergent Subsequence\\
   Ces\`aro Means in Orlicz Spaces}
\author{Ushangi Goginava}
\address{U. Goginava, Department of Mathematical Sciences\\
	United Arab Emirates University, P.O. Box No. 15551\\
	Al Ain, Abu Dhabi, UAE}
\email{zazagoginava@gmail.com; ugoginava@uaeu.ac.ae}
\date{}

\begin{abstract}
	Let $\Phi:[0,\infty)\to[0,\infty)$ be finite, convex, and nondecreasing,
	with $\Phi(0)=0$ and $\Phi\not\equiv0$. Suppose that $L^\Phi(\T)$
	contains a function whose symmetric Fourier partial sums are unbounded
	almost everywhere. We show that this divergence transfers to
	subsequence Ces\`aro means within the same Orlicz space. More precisely,
	there exist $g\in L^\Phi(\T)$ and a strictly increasing sequence of
	positive integers $(a_k)$ such that
	\[
	\limsup_{N\to\infty}
	\left|\frac1N\sum_{k=1}^N S_{a_k}g(x)\right|=\infty
	\qquad\text{for almost every }x\in\T.
	\]
	Combining the transfer principle with Konyagin's divergence theorem and
	a convex majorant construction, we obtain the same divergence with
	$g\in L^1(\T)$ and $\int_{\T}\Psi(|g(x)|)\,dx<\infty$ for every finite
	nondecreasing $\Psi:[0,\infty)\to[0,\infty)$ with $\Psi(0)=0$ and
	\[
	\Psi(t)=o\!\left(t\sqrt{\frac{\log t}{\log\log t}}\right)
	\qquad (t\to\infty).
	\]
	In particular, for every $0<\alpha<\tfrac12$, the divergent example can
	be chosen in $L(\log L)^\alpha(\T)$.
\end{abstract}

\maketitle

\section{Introduction}

\subsection{Partial sums}

Let $\T=\mathbb{R}/(2\pi\Z)$, equipped with Lebesgue measure. For
$u\in L^1(\T)$, we write
\[
  \widehat u(k)=\frac{1}{2\pi}\int_0^{2\pi}u(x)e^{-ikx}\dd x,
  \qquad
  S_m u(x)=\sum_{|k|\le m}\widehat u(k)e^{ikx},
  \qquad m\ge0.
\]

Carleson~\cite{Carl1} proved that $S_m f$ converges to $f$ almost
everywhere for every $f\in L^2(\T)$. Determining the weakest
integrability condition that ensures this convergence is a central
problem in the theory of trigonometric series. Antonov~\cite{Ant} proved
almost-everywhere convergence when $f\in L^1(\T)$ and
\[
  |f|\log(1+|f|)\log\log\log(20+|f|)\in L^1(\T).
\]

Kolmogorov~\cite{Kolm1} constructed an integrable function whose
trigonometric Fourier series diverges almost everywhere. He
subsequently constructed an everywhere divergent Fourier
series~\cite{Kolm2,Zygmund}. K\"orner~\cite{Korn} proved that if a
nondecreasing function $\varphi:[0,\infty)\to[0,\infty)$ satisfies
$\varphi(u)=o(u\log\log u)$ as $u\to\infty$, then there is an
$f\in L^1(\T)$ such that
\[
  \int_{\T}\varphi(|f(x)|)\dd x<\infty
  \qquad\text{and}\qquad
  \limsup_{m\to\infty}|S_m f(x)|=\infty
  \quad\text{for every }x\in\T.
\]

Hardy~\cite{Hardy} proved that $S_m f(x)=o(\log m)$ almost
everywhere for every $f\in L^1(\T)$. Chen~\cite{Chen} showed that for any
positive sequence $\psi(m)=o(\log\log m)$, there is a real-valued
$f\in L^1(\T)$ such that for every $x\in\T$, the inequality
$S_m f(x)>\psi(m)$ holds for infinitely many $m$. Oskolkov~\cite{Osk1}
related almost-everywhere growth bounds for subsequences of Fourier
partial sums to the Lebesgue constants associated with the corresponding
index sets. He also obtained almost everywhere bounds for subsequences
of Fourier partial sums in~\cite{Osk2}.

Konyagin~\cite{Kon} proved that if $\varphi:[0,\infty)\to[0,\infty)$
satisfies
\[
  \varphi(u)=o\!\left(u\sqrt{\frac{\log u}{\log\log u}}\right)
  \qquad (u\to\infty)
\]
and $\varphi(u)/u$ is nondecreasing on $(0,\infty)$, then there exists
$f\in L^1(\T)$ such that
$\int_{\T}\varphi(|f(x)|)\dd x<\infty$ and the Fourier partial sums of
$f$ are unbounded at every point of $\T$. Further divergence results
for partial sums and summability means can be found in the work of
Gosselin~\cite{Gos}, Tandori~\cite{Tand1969}, Totik~\cite{Tot}, Karagulyan \cite{Kar1,Kar2}  and
Goginava and Mukhamedov~\cite{GogMukh}.

The results of Antonov~\cite{Ant} and Konyagin~\cite{Kon} leave a gap
between the respective integrability conditions for convergence and
divergence. The problem of determining the sharp condition for
almost-everywhere convergence is closely related to Zygmund's
$L\log L$ conjecture~\cite{Zygmund}.

\subsection{Ces\`aro means along subsequences}

For a strictly increasing sequence of positive integers
$\mathbf a=(a_k)_{k\ge1}$, define
\begin{equation}\label{eq:averages}
  A_N^{\mathbf a}u(x)=\frac1N\sum_{k=1}^N S_{a_k}u(x),
  \qquad N\ge1.
\end{equation}

In 1936, Zalcwasser~\cite{Zalcwasser1936} showed that for every
$f\in L^1(\T)$,
\begin{equation}\label{k2}
  \frac{1}{m+1}\sum_{k=0}^{m}S_{k^2}f(x)\longrightarrow f(x)
  \quad\text{for almost every }x\in\T.
\end{equation}
This result led to the following questions \cite{Zalcwasser1936}.

\medskip
\noindent\textbf{Question 1.}
Does $A_N^{\mathbf a}f$ converge to $f$ almost everywhere for every
$f\in L^1(\T)$ and every strictly increasing sequence $\mathbf a$?

\medskip
\noindent\textbf{Question 2.}
Does \eqref{k2} still hold if $k^2$ is replaced by $k^r$, where
$r\in\N$ and $r>2$?

\medskip
The uniform convergence of means along special subsequences was studied
by Baiarstanova~\cite{Baiar}, Bugrov~\cite{Bug}, and Long~\cite{Long}.
Carleson~\cite{Carl2} and, independently, Zagorodni\u{\i} and
Trigub~\cite{ZT} proved that for a convex sequence $(a_k)$, meaning that
$a_{k+1}-a_k$ is nondecreasing, the condition
\begin{equation}\label{CTZ}
  \sup_{n\ge1}\frac{\log a_n}{\sqrt n}<\infty
\end{equation}
is necessary and sufficient for $A_N^{\mathbf a}f$ to converge uniformly
to $f$ for every continuous function $f$ on $\T$. This problem is
closely connected with Salem's work on strong summability~\cite{Sal}.
For background on linear summability methods, see~\cite{Ef}.

G\'at~\cite{gat2023} answered Question~1 in the negative by constructing
a strictly increasing sequence $\mathbf a$ and a function
$f\in L^1(\T)$ for which the means \eqref{eq:averages} diverge almost
everywhere. He also showed that a convex index set has the convergence
property along every subsequence precisely when it is a finite union
of lacunary sequences. In earlier work~\cite{gatConstr},
he proved almost-everywhere convergence for every integrable function
under a growth condition that includes lacunary sequences. A
characterization of all individual sequences $\mathbf a$ for which
\eqref{eq:averages} converges almost everywhere for every integrable
function remains open (see~\cite{Gog1}).

The author~\cite{Gog2} answered Question~2 affirmatively in a stronger
pointwise form. Let $P\in\mathbb{Q}[x]$ be an integer-valued polynomial
of degree $r\ge2$ with positive leading coefficient, and let
$\mathbf a=(a_k)_{k\ge1}$ be a strictly increasing sequence of positive
integers with $a_k=P(k)$ for all sufficiently large $k$. Then for every
$f\in L^1(\T)$ and every Lebesgue point $x$ of $f$,
\[
  A_N^{\mathbf a}f(x)\longrightarrow f(x).
\]

Belinsky~\cite{Belinsky1984,Belinsky1997} studied Ces\`aro means along
nonpolynomial subsequences. He constructed a sequence $a_k\asymp
\exp(k^{1/3})$ for which $A_N^{\mathbf a}f$ converges to $f$ at every
Lebesgue point of every integrable function. For convex sequences, he
conjectured that \eqref{CTZ} is necessary and sufficient for convergence
at every Lebesgue point of every integrable function. The
author~\cite{Gog1} disproved the sufficiency of \eqref{CTZ} in this
setting. For background on summability at Lebesgue points,
see~\cite{Fad,Weisz}.

Throughout, we assume that
\begin{equation}\label{eq:Phi-assumptions}
  \begin{gathered}
    \Phi:[0,\infty)\longrightarrow[0,\infty)
    \text{ is finite, convex, and nondecreasing},\\
    \Phi(0)=0,\qquad \Phi\not\equiv0.
  \end{gathered}
\end{equation}
For a measurable function $u$ on $\T$, we use the Orlicz modular
and space~\cite{KR} given by
\[
  \rho_\Phi(u)=\int_{\T}\Phi(|u(x)|)\dd x,
  \qquad
  L^\Phi(\T)=\{u:\rho_\Phi(cu)<\infty\text{ for some }c>0\}.
\]

By regularity of Ces\`aro summation, convergence of the partial sums
along $\mathbf a$ implies convergence of their means to the same limit.
Konyagin~\cite{Kon2} obtained divergence results along prescribed
subsequences of partial sums. For lacunary subsequences,
Lie~\cite{Lie,Lie2} established convergence results and disproved a
conjecture of Konyagin on the endpoint space. G\'at~\cite{gatZ} showed
that for any unbounded convex sequence of positive integers, the Riesz
logarithmic means of the associated subsequence of partial sums converge
almost everywhere for every integrable function.

For Ces\`aro means, G\'at~\cite{gat2023} obtained his divergence result
using polynomials from a construction of Tandori~\cite{Tand}.

\medskip
\noindent\textbf{Question 3.}
If an Orlicz space contains a function whose Fourier partial sums are
unbounded almost everywhere, does it also contain a function whose
Ces\`aro means along some strictly increasing subsequence are unbounded
almost everywhere?

\medskip
The following theorem answers Question~3 affirmatively.

\begin{theorem}\label{th-main}
Let $\Phi$ satisfy \eqref{eq:Phi-assumptions}. Suppose that there exists
$f\in L^\Phi(\T)$ such that
\begin{equation}\label{eq:unbounded-partial-sums}
  \sup_{n\ge1}|S_n f(x)|=\infty
  \qquad\text{for almost every }x\in\T.
\end{equation}
Then there exist $g\in L^\Phi(\T)$ and a strictly increasing sequence
of positive integers $\mathbf a=(a_k)_{k\ge1}$ such that
\begin{equation}\label{div}
  \limsup_{N\to\infty}|A_N^{\mathbf a}g(x)|=\infty
  \qquad\text{for almost every }x\in\T.
\end{equation}
\end{theorem}

Combining Theorem~\ref{th-main} with Konyagin's
theorem~\cite{Kon} gives the following result.

\begin{theorem}\label{Div-Orl}
Let $\Phi$ satisfy \eqref{eq:Phi-assumptions} and
\begin{equation}\label{ph}
  \Phi(u)=o\!\left(u\sqrt{\frac{\log u}{\log\log u}}\right)
  \qquad (u\to\infty).
\end{equation}
Then there exist $g\in L^\Phi(\T)$ and a strictly increasing sequence
of positive integers $\mathbf a=(a_k)_{k\ge1}$ such that \eqref{div}
holds.
\end{theorem}

A convex majorant yields an extension to general nondecreasing
integrability functions with the same growth condition.

\begin{theorem}\label{Div-Kon}
Let $\Psi:[0,\infty)\to[0,\infty)$ be finite and nondecreasing, with
$\Psi(0)=0$. Suppose that
\[
  \Psi(u)=o\!\left(u\sqrt{\frac{\log u}{\log\log u}}\right)
  \qquad (u\to\infty).
\]
Then there exist $g\in L^1(\T)$ with
$\int_{\T}\Psi(|g(x)|)\dd x<\infty$ and a strictly increasing sequence
of positive integers $\mathbf a=(a_k)_{k\ge1}$ such that \eqref{div}
holds.
\end{theorem}

\section{Proof of Theorem~\ref{th-main}}

\begin{proof}
Write $\|\cdot\|_1$ for the $L^1(\T)$ norm and
$\|\cdot\|_\infty$ for the supremum norm of a continuous function on
$\T$. Choose $t_0>0$ with $\Phi(t_0)>0$. Convexity and $\Phi(0)=0$ imply
that $\Phi(t)/t\ge\Phi(t_0)/t_0$ for $t\ge t_0$. Thus
\begin{equation}\label{eq:l1-bound}
  \|u\|_1\le 2\pi t_0+\frac{t_0}{\Phi(t_0)}\rho_\Phi(u).
\end{equation}
In particular, $L^\Phi(\T)\subset L^1(\T)$, and any $u$ with
$\rho_\Phi(u)\le1$ satisfies $\|u\|_1\le B$, where
$B=2\pi t_0+t_0/\Phi(t_0)$.

Choose $c>0$ with $\rho_\Phi(cf)<\infty$ and put
$v=\tfrac c2(f-\widehat f(0))$. By monotonicity and convexity of $\Phi$,
\[
  \rho_\Phi(v)\le \tfrac12\rho_\Phi(cf)
    +\pi\Phi(c|\widehat f(0)|)<\infty.
\]
Set $\lambda=(1+\rho_\Phi(v))^{-1}$ and $h=\lambda v$. Then
$\widehat h(0)=0$ and $\rho_\Phi(h)\le1$, since
$\Phi(\lambda t)\le\lambda\Phi(t)$ for $0<\lambda\le1$.
Subtracting the constant Fourier coefficient and multiplying by a
nonzero scalar preserve \eqref{eq:unbounded-partial-sums}, so
$\sup_{m\ge1}|S_m h(x)|=\infty$ almost everywhere.

\medskip
\noindent\textbf{Step 1. Construction of a polynomial.}
For every $U>0$ and $\varepsilon>0$, we construct an integer $M\ge1$,
a trigonometric polynomial $P$, and a measurable set $E\subset\T$
such that
\begin{gather*}
  \deg P\le M,\qquad \widehat P(0)=0,\qquad
  \rho_\Phi(P)\le1,\qquad \|P\|_1\le B,\\
  |\T\setminus E|\le\varepsilon,\qquad
  \max_{1\le m\le M}|S_m P(x)|>U\quad (x\in E).
\end{gather*}
Indeed, the sets
\[
  B_J=\left\{x\in\T:\max_{1\le m\le J}|S_m h(x)|>U+1\right\}
\]
increase to a set of full measure. Choose $J\ge1$ with
$|\T\setminus B_J|\le\varepsilon$ and put $E=B_J$.

For $R\ge J$, consider the Fej\'er polynomial
\[
  \sigma_R h(x)=\frac1{R+1}\sum_{r=0}^R S_r h(x)
    =\frac1{2\pi}\int_{\T} h(x-y)F_R(y)\dd y,
  \qquad F_R=\frac1{R+1}\sum_{r=0}^R D_r,
\]
where $D_r(y)=\sum_{|k|\le r}e^{iky}$ is the Dirichlet kernel. The
Fej\'er kernel satisfies $F_R\ge0$ and
$(2\pi)^{-1}\int_{\T}F_R(y)\dd y=1$. It follows from the triangle
inequality, monotonicity, and Jensen's inequality that
\[
  \Phi(|\sigma_R h(x)|)\le
  \frac1{2\pi}\int_{\T}\Phi(|h(x-y)|)F_R(y)\dd y.
\]
Integration and translation invariance give
$\rho_\Phi(\sigma_R h)\le\rho_\Phi(h)\le1$.

For $1\le m\le J$, we have
\[
  S_m(\sigma_R h)
  =\frac1{R+1}\sum_{r=0}^{m}S_r h+\frac{R-m}{R+1}S_m h.
\]
Consequently,
\[
  \|S_m(\sigma_R h)-S_m h\|_\infty
  \le\frac{\sum_{r=0}^{m}\|S_r h\|_\infty
          +(m+1)\|S_m h\|_\infty}{R+1}.
\]
Choose $R\ge J$ sufficiently large that this bound is at most $1$
for every $1\le m\le J$. For each $x\in E$, some $1\le m\le J$
satisfies $|S_m h(x)|>U+1$, hence $|S_m(\sigma_R h)(x)|>U$.
Take $P=\sigma_R h$ and $M=R$. The polynomial $P$ has degree at most
$M$ and $\widehat P(0)=\widehat h(0)=0$. The bound
$\|P\|_1\le B$ follows from \eqref{eq:l1-bound}.

\medskip
\noindent\textbf{Step 2. Choice of the polynomials and thresholds.}
Set $H_0=0$. Given $H_{i-1}$, let
\[
  U_i=2^i(H_{i-1}+i+2),\qquad \varepsilon_i=2^{-i}.
\]
By Step~1, there are $P_i$, $M_i$, and $E_i$ with
\begin{gather*}
  \deg P_i\le M_i,\qquad \widehat P_i(0)=0,\qquad
  \rho_\Phi(P_i)\le1,\qquad \|P_i\|_1\le B,\\
  |\T\setminus E_i|\le2^{-i},\qquad
  \max_{1\le m\le M_i}|S_m P_i(x)|>U_i\quad(x\in E_i).
\end{gather*}
Define
\[
  Q_i=\max_{1\le m\le M_i}\|S_m P_i\|_\infty,\qquad
  H_i=H_{i-1}+2^{-i}Q_i=\sum_{j=1}^i2^{-j}Q_j.
\]
These quantities are finite scalars, and $\|P_i\|_\infty\le Q_i$
because $P_i=S_{M_i}P_i$.

\medskip
\noindent\textbf{Step 3. Construction of the block lengths and endpoints.}
Set $N_0=0$. For $i\ge1$, put $n_{i,0}=N_{i-1}$ and define
recursively, for $1\le m\le M_i$,
\[
  L_{i,m}=1+\bigl\lceil 2H_i n_{i,m-1}\bigr\rceil,\qquad
  n_{i,m}=n_{i,m-1}+L_{i,m}.
\]
Set $N_i=n_{i,M_i}$. Each $L_{i,m}$ is a positive integer, so the
blocks of positions $n_{i,m-1}+1,\ldots,n_{i,m}$ partition the positive
integers.

\medskip
\noindent\textbf{Step 4. Construction of the index sequence.}
Set $a_0=0$. Once $a_{N_{i-1}}$ is specified, choose an integer $q_i$
with
\[
  q_i>\max\{a_{N_{i-1}},L_{i,1},\ldots,L_{i,M_i}\}.
\]
For $1\le m\le M_i$ and $0\le t<L_{i,m}$, set
\begin{equation}\label{eq:index-block}
  a_{n_{i,m-1}+t+1}=q_i m+t .
\end{equation}
In particular, $a_{N_i}=q_i M_i+L_{i,M_i}-1$. Within each block the
indices increase by one. The last index of block $m$ is less than
$q_i(m+1)$, and the next stage begins with $q_{i+1}>a_{N_i}$.
Thus $\mathbf a=(a_k)_{k\ge1}$ is strictly increasing.

\medskip
\noindent\textbf{Step 5. Construction of the function.}
Define
\[
  g(x)=\sum_{i=1}^\infty 2^{-i}P_i(q_i x),
  \qquad
  G_r(x)=\sum_{i=1}^r2^{-i}P_i(q_i x),\qquad G_0=0.
\]
For each positive integer $q$, the map $x\mapsto qx$ on $\T$ preserves
Lebesgue measure, as follows by splitting the integral after the
substitution $y=qx$ into $q$ periods. Thus
$\sum_{i\ge1}2^{-i}\|P_i(q_i\,\cdot)\|_1\le B$, so the series
converges in $L^1(\T)$ and, by Tonelli's theorem, absolutely almost
everywhere.

By monotonicity and convexity of $\Phi$, with weight $2^{-r}$ assigned
to zero,
\[
  \Phi(|G_r(x)|)
  \le \Phi\!\left(\sum_{i=1}^r2^{-i}|P_i(q_i x)|\right)
  \le\sum_{i=1}^r2^{-i}\Phi(|P_i(q_i x)|).
\]
Hence $\rho_\Phi(G_r)\le\sum_{i=1}^r2^{-i}\rho_\Phi(P_i)\le1$.
The finite convex function $\Phi$ is continuous on $(0,\infty)$ and
at zero, since $0\le\Phi(t)\le t\Phi(1)$ for $0\le t\le1$.
Fatou's lemma now gives
\[
  \rho_\Phi(g)\le\liminf_{r\to\infty}\rho_\Phi(G_r)\le1.
\]
In particular, $g\in L^\Phi(\T)$.

\medskip
\noindent\textbf{Step 6. Almost everywhere divergence.}
For every trigonometric polynomial $P$, every positive integer $q$,
and integers $m\ge0$ and $0\le t<q$, we have
\begin{equation}\label{Sm}
  S_{qm+t}\bigl(P(q\,\cdot)\bigr)(x)=(S_m P)(qx).
\end{equation}
Indeed, a term $\widehat P(j)e^{ijx}$ becomes
$\widehat P(j)e^{iqjx}$ under dilation, and $|qj|\le qm+t$ holds
exactly when $|j|\le m$.

For $1\le m\le M_i$ and $0\le t<L_{i,m}$, write $a=q_i m+t$.
For every $j<i$, all frequencies of $P_j(q_j\,\cdot)$ have absolute
value at most $q_jM_j\le a_{N_j}\le a_{N_{i-1}}<a$. For every
$j>i$, the zero Fourier coefficient of $P_j$ vanishes, and the
nonzero frequencies of $P_j(q_j\,\cdot)$ have absolute value at least
$q_j>a_{N_{j-1}}\ge a_{N_i}\ge a$. The $L^1$ convergence in Step~5
allows us to apply $S_a$ to the series, since each fixed Fourier
partial sum is a continuous operator from $L^1(\T)$ to $C(\T)$.
Using \eqref{Sm} for the $i$th term gives
\begin{equation}\label{V}
  S_{q_i m+t}g(x)=G_{i-1}(x)+2^{-i}(S_m P_i)(q_i x)
  =:V_{i,m}(x).
\end{equation}
In particular, every partial sum in block $(i,m)$ has the same value
$V_{i,m}$. Also,
\begin{equation}\label{up}
  \|V_{i,m}\|_\infty
  \le \|G_{i-1}\|_\infty+2^{-i}Q_i
  \le H_{i-1}+2^{-i}Q_i=H_i.
\end{equation}

At the end of block $(i,m)$, equations \eqref{eq:index-block}
and~\eqref{V} yield
\begin{align*}
  A_{n_{i,m}}^{\mathbf a}g(x)
  &=\frac1{n_{i,m}}\left(
      \sum_{k=1}^{n_{i,m-1}}S_{a_k}g(x)
      +\sum_{t=0}^{L_{i,m}-1}S_{q_i m+t}g(x)\right)\\
  &=\frac1{n_{i,m}}\left(
      \sum_{k=1}^{n_{i,m-1}}S_{a_k}g(x)
      +L_{i,m}V_{i,m}(x)\right).
\end{align*}
For $k\le n_{i,m-1}$, the index $a_k$ belongs to a block from a stage
$j\le i$, and therefore $\|S_{a_k}g\|_\infty\le H_j\le H_i$ by
\eqref{V} and~\eqref{up}. Subtracting $V_{i,m}$ and using Step~3,
we obtain
\begin{align}
  \|A_{n_{i,m}}^{\mathbf a}g-V_{i,m}\|_\infty
  &\le\frac1{n_{i,m}}\sum_{k=1}^{n_{i,m-1}}
    \bigl(\|S_{a_k}g\|_\infty+\|V_{i,m}\|_\infty\bigr)\notag\\
  &\le\frac{2H_i n_{i,m-1}}{n_{i,m-1}+L_{i,m}}\le1.
  \label{eq:average-close}
\end{align}

Put $E_i'=\{x\in\T:q_i x\in E_i\}$, where $q_i x$ is taken on
$\T$. By measure preservation, $|\T\setminus E_i'|\le2^{-i}$. Set
\[
  F=\bigcup_{r=1}^\infty\bigcap_{i\ge r}E_i'.
\]
For every $r$,
\[
  |\T\setminus F|
  \le\left|\bigcup_{i\ge r}(\T\setminus E_i')\right|
  \le\sum_{i\ge r}2^{-i}\longrightarrow0
  \qquad(r\to\infty).
\]
Thus $F$ has full measure. Fix $x\in F$. For every sufficiently large
$i$, we have $q_i x\in E_i$, so there exists $1\le m_i\le M_i$ with
$|(S_{m_i}P_i)(q_i x)|>U_i$. By \eqref{V} and Step~2,
\[
  |V_{i,m_i}(x)|
  \ge 2^{-i}|(S_{m_i}P_i)(q_i x)|-|G_{i-1}(x)|
  > 2^{-i}U_i-H_{i-1}=i+2.
\]
It follows from \eqref{eq:average-close} that
$|A_{n_{i,m_i}}^{\mathbf a}g(x)|>i+1$. Since $n_{i,m_i}>N_{i-1}\to\infty$,
this proves \eqref{div} for every $x\in F$.
\end{proof}

\section{Proofs of Theorems~\ref{Div-Orl} and~\ref{Div-Kon}}

\begin{proof}[Proof of Theorem~\ref{Div-Orl}]
Convexity and $\Phi(0)=0$ imply that $\Phi(u)/u$ is nondecreasing
on $(0,\infty)$. Under \eqref{ph}, Konyagin's theorem~\cite{Kon},
applied with $\varphi=\Phi$ and $\psi(m)\equiv1$ in his notation,
gives $f\in L^1(\T)$ such that $\rho_\Phi(f)<\infty$ and the
Fourier partial sums of $f$ are unbounded at every point.
Theorem~\ref{th-main} therefore gives \eqref{div}.
\end{proof}

For Theorem~\ref{Div-Kon}, we use the following convex majorant.

\begin{proposition}
Let $\Psi:[0,\infty)\to[0,\infty)$ be finite and nondecreasing.
Suppose that
\[
  \Psi(t)=o\!\left(t\sqrt{\frac{\log t}{\log\log t}}\right)
  \qquad (t\to\infty).
\]
Then there exists $\Phi$ satisfying \eqref{eq:Phi-assumptions} and
\eqref{ph} such that $\Phi(t)\ge\Psi(t)$ for all sufficiently large
$t$.
\end{proposition}

\begin{proof}
Let $T=e^e$ and put
\[
  L(t)=\sqrt{\frac{\log t}{\log\log t}},\qquad t\ge T.
\]
With $x=\log t$, we have $L(t)^2=x/\log x$. This function of $x$
tends to infinity and has derivative
$(\log x-1)/(\log x)^2\ge0$ for $x\ge e$. Thus $L$ is nondecreasing
and tends to infinity. Also, for $t\ge T$,
\[
  \frac{L(2t)^2}{L(t)^2}
  =\frac{\log(2t)}{\log t}\frac{\log\log t}{\log\log(2t)}\le2.
\]

Define
\[
  A(s)=
  \begin{cases}
    0,&0\le s<T,\\[2pt]
    \displaystyle\sup_{T\le u\le s}\frac{\Psi(u)}{u},&s\ge T.
  \end{cases}
\]
The function $A$ is nonnegative and nondecreasing. 


Given $\varepsilon>0$, choose $R\ge T$ such that
$\Psi(u)/u\le\varepsilon L(u)$ for every $u\ge R$. For $s\ge R$,
splitting the supremum at $R$ and using the monotonicity of $L$ gives
\[
  A(s)\le\max\{A(R),\varepsilon L(s)\}.
\]
Since $L(s)\to\infty$, we have
$\limsup_{s\to\infty}A(s)/L(s)\le\varepsilon$. As
$\varepsilon>0$ was arbitrary, $A(s)=o(L(s))$.

Set
\[
  \Phi(t)=t+\int_0^{2t}A(s)\dd s,\qquad t\ge0.
\]
The integral is finite because the monotone function $A$ is bounded
on compact intervals. Also, $\Phi(0)=0$, $\Phi(t)\ge t$, and $\Phi$
is nondecreasing. For $0\le x<y<z$, monotonicity of $A$ gives
\[
  \frac{\Phi(y)-\Phi(x)}{y-x}
  \le 1+2A(2y)
  \le \frac{\Phi(z)-\Phi(y)}{z-y}.
\]
The ordered secant slopes imply that $\Phi$ is convex.

For $t\ge T$, we have $A(s)\ge A(t)\ge \Psi(t)/t$ throughout
$[t,2t]$. Therefore
\[
  \Phi(t)\ge\int_t^{2t}A(s)\dd s\ge tA(t)\ge\Psi(t).
\]
Finally, $\Phi(t)\le t+2tA(2t)$, so
\[
  0\le\frac{\Phi(t)}{tL(t)}
  \le\frac1{L(t)}+2\frac{A(2t)}{L(2t)}\frac{L(2t)}{L(t)}
  \le\frac1{L(t)}+2\sqrt{2}\,\frac{A(2t)}{L(2t)}
  \longrightarrow0.
\]
This proves \eqref{ph}.
\end{proof}

\begin{proof}[Proof of Theorem~\ref{Div-Kon}]
Choose $\Phi$ as in the proposition, and let $T_0>0$ be such that
$\Phi(t)\ge\Psi(t)$ for $t\ge T_0$. By Theorem~\ref{Div-Orl}, there
exist $u\in L^\Phi(\T)$ and a sequence $\mathbf a$ for which
$|A_N^{\mathbf a}u(x)|$ has infinite limsup almost everywhere.
Choose $c>0$ with $\rho_\Phi(cu)<\infty$ and set $g=cu$. Then
$g\in L^1(\T)$ by \eqref{eq:l1-bound}, and
\[
  \int_{\T}\Psi(|g(x)|)\dd x
  \le 2\pi\Psi(T_0)+\rho_\Phi(g)<\infty.
\]
Linearity of $A_N^{\mathbf a}$ and $c>0$ yield \eqref{div}.
\end{proof}

\section{Declarations}

\noindent\textbf{Conflicts of interest.}
The author declares that there are no conflicts of interest.

\medskip
\noindent\textbf{Data availability.}
Not applicable.

\medskip
\noindent\textbf{Funding.}
This research received no external funding.

\end{document}